\documentclass[Threeside,11pt]{article}
\usepackage{etoolbox}
\makeatletter
\patchcmd{\thebibliography}
{\list}
{\small          % bibliography font
	\setstretch{1.2}% bibliography line spacing
	\list}
{}{}
\makeatother
\usepackage{setspace}
\usepackage{tikz}
\usepackage{float}
\definecolor{myPurple}{RGB}{109,90,207}
\definecolor{myGreen}{RGB}{4,130,67}
\definecolor{myGold}{RGB}{253,177,71}
\definecolor{myBurgundy}{RGB}{63,1,44}
\definecolor{myTeal}{RGB}{8,119,127}
\definecolor{myCream}{RGB}{255,216,177}
\definecolor{myOrange}{RGB}{225,119,1}
\usetikzlibrary{arrows.meta,bending,calc}
\tikzset{
	ball3Donly/.style={
		circle, minimum size=1.4cm,
		shading=ball,
		ball color=myPurple,
		draw=myPurple
	}
}
\pgfmathsetmacro{\wNear}{2.0pt}
\pgfmathsetmacro{\wMid}{1.3pt}
\pgfmathsetmacro{\wFar}{0.7pt}
\pgfmathsetmacro{\bend}{6mm}
\usepackage[latin1]{inputenc}
\usepackage[english]{babel}
\usepackage{amsmath}
\usepackage{amsthm}
\IfFileExists{algorithm.sty}{\usepackage{algorithm}}{}
\usepackage{cite}
\usepackage{amsfonts}
\usepackage{amssymb}
\usepackage{mathrsfs}
\usepackage{graphicx}
\usepackage{colortbl,dcolumn}
\usepackage{marvosym}
\IfFileExists{ifsym.sty}{\usepackage{ifsym}}{}
\usepackage{paralist}
\usepackage{xcolor}
\usepackage{subcaption}
\usepackage{adjustbox}
\usepackage{enumitem}
\usepackage{booktabs,tabularx}
\usepackage[colorlinks,citecolor=blue,
linkcolor=blue,hypertexnames=false]{hyperref} 
\allowdisplaybreaks
\IfFileExists{mathx10.tfm}{%
\DeclareFontFamily{U}{mathx}{\hyphenchar\font45}
\DeclareFontShape{U}{mathx}{m}{n}{
	<5> <6> <7> <8> <9> <10>
	<10.95> <12> <14.4> <17.28> <20.74> <24.88>
	mathx10
}{}
\DeclareSymbolFont{mathx}{U}{mathx}{m}{n}
\DeclareMathAccent{\widecheck}{0}{mathx}{"71}
}{}
\usepackage{graphicx}
\usepackage{caption}
\usepackage{amsthm}

\newtheorem{lemma}{\bf Lemma}[section]

\newtheorem{remark}{\bf Remark}[section]

\numberwithin{equation}{section}

\allowdisplaybreaks
\newtheorem{theorem}{Theorem}[section]

\theoremstyle{remark}

\allowdisplaybreaks
\theoremstyle{remark}

\begin{document}
\title{{\sl Lacunary Fourier spectra permit KAM theory under merely continuous perturbations}}
\author{Zhicheng Tong\thanks{School of Mathematics, Jilin University, Changchun 130012, P. R.  China. Email: \url{tongzc25@jlu.edu.cn}}
    \and
    Yong Li\thanks{Corresponding author. School of Mathematics, Jilin University, Changchun 130012, P. R.  China;   Center for Mathematics and Interdisciplinary Sciences,  Northeast  Normal  University, Changchun 130024, P. R. China. Email: \url{liyong@jlu.edu.cn}}
}
\date{}
\maketitle

\begin{abstract}
Beyond the usual arithmetic and regularity conditions, we identify the Fourier structure of the perturbation as a third fundamental factor in classical KAM theory. By exploiting this structure, we establish a KAM theorem for torus flows at the lowest regularity compatible with $C^1$ conjugacy, namely continuity. For any prescribed modulus of continuity $\mu$, we construct a space of lacunary Fourier series on $\mathbb{T}^n$, $n\geqslant2$, containing arbitrarily small perturbations that violate $\mu$ in every coordinate direction. Nevertheless, for each Diophantine frequency, every sufficiently small perturbation in this space admits a time-preserving $C^1$ linearization via a modifying term. Moreover, both the Fourier support and the norm are fixed independently of the frequency and its Diophantine exponent. A key technical innovation in the proof is a new blockwise averaging--KAM scheme. To our knowledge, this is the first KAM theorem for such a class of merely continuous perturbations.\\[2mm]
{\bf Keywords:} {KAM theory, linearization of torus flows, lacunary Fourier series, moduli of continuity, small divisors}\\[2mm]
{\bf 2020 Mathematics Subject Classification:} {37C15, 37C55, 42B05, 42A55}
\end{abstract}

\tableofcontents

\section{Introduction}
\subsection{Motivation and background}
The celebrated KAM theory originates from the work of Kolmogorov~\cite{Kol54}, Arnol'd~\cite{Arn63} and Moser~\cite{Mos62} on the persistence of quasiperiodic motion under small perturbations. For the classical theory we refer to the lecture of P\"oschel~\cite{Pos01} and the survey of Sevryuk~\cite{Sev03}. The theory now extends to infinite-dimensional Hamiltonian systems, including Hamiltonian partial differential equations, as surveyed by Kuksin~\cite{Kuk04}  and Chierchia--Procesi~\cite{CP18}. It is generally believed that two features play a central role in classical KAM theorems. Arithmetic nonresonance conditions on the frequency control the small divisors, while the regularity of the perturbation supplies the Fourier decay needed to compensate for them. This raises the following fundamental and interesting question:
\begin{center}
\textbf{\textit{Does there exist a third key factor in classical KAM theory?}}
\end{center}
\noindent We answer this question affirmatively in Theorem~\ref{thm:one} below. The third key factor is the  \textit{Fourier structure} of the perturbation, namely the set of modes at which its coefficients are nonzero. Given \textit{any} modulus of continuity $\mu$, we construct a space of continuous perturbations whose Fourier series are supported on a \textit{lacunary} sequence of blocks. %We fix the blocks and their norm before specifying the frequency or its Diophantine exponent. 
Then, for each Diophantine frequency, we obtain the desired KAM conjugacy by adding any sufficiently small perturbation from this space\footnote{Here, the smallness threshold may depend on the frequency.} and subtracting a suitable constant. Moreover, every ball about zero contains a perturbation whose oscillation along \textit{each} coordinate direction \textit{exceeds} every constant multiple of $\mu$ at arbitrarily small scales.

We use the modifying-term formulation of Moser~\cite{Mos66,Mos67}, in the notation of P\"oschel~\cite{Pos21}. On $\mathbb{T}^n=\mathbb{R}^n/(2\pi\mathbb{Z})^n$, $n\geqslant2$, let $N=\sum_{i=1}^n\omega_i\partial_i$ be the constant vector field with frequency $\omega$. For a real vector field $P$ we seek a constant vector $Y$ and a $C^1$ diffeomorphism $\Psi$, homotopic to the identity, such that
\begin{equation}\label{eq:conj}
 \Psi^*(N+P-Y)=N,\quad
 D\Psi(x)\,\omega=\omega+P(\Psi(x))-Y .
\end{equation}
Thus the orbit through $\Psi(x)$ is $t\mapsto\Psi(x+t\omega)$, with no change of time. A $C^1$ conjugacy requires $P$ to be continuous, since $P=(D\Psi\circ\Psi^{-1})\omega-\omega+Y$. We identify vector fields with their coefficient vectors and use normalized Haar measure on $\mathbb{T}^n$. For $k\in\mathbb{Z}^n$, we write $e_k(x)=e^{i\langle k,x\rangle}$ and denote by $p_k$ the corresponding Fourier coefficient of $P$. Since $P$ is real, $p_{-k}=\overline{p_k}$. Throughout this paper, we assume the usual Diophantine condition for the frequency $ \omega $:
\begin{equation}\label{eq:dio}
 |\langle k,\omega\rangle|\geqslant\frac{\alpha}{|k|^\tau},\quad
 0\ne k\in\mathbb{Z}^n,\quad 0<\alpha\leqslant1,\quad n-1\leqslant\tau<+\infty ,
\end{equation}
where $|k|=\sum_{i=1}^n|k_i|$. Unless otherwise indicated, we use the Euclidean norm for vectors and the induced operator norm for matrices.

Under \eqref{eq:dio}, P\"oschel~\cite{Pos21} solved \eqref{eq:conj} for perturbations small in a weighted Fourier norm of order $\tau+1$. When $\tau=n-1$, this allows perturbations below $C^n$ (for background and related results, see R\"ussmann~\cite{Rus75}, Zehnder~\cite{Zeh75}, Albrecht~\cite{Alb05}, Paulusch~\cite{Pau26a} and the authors~\cite{TL23,TL26}). For low-regularity KAM theorems in Hamiltonian systems, see Salamon~\cite{Sal04}, Albrecht~\cite{Alb07}, Bounemoura~\cite{Bou20}, Koudjinan~\cite{Kou20}, the authors~\cite{TL25}, Paulusch~\cite{Pau26b,Pau26c} and Alazard--Shao~\cite{AS26}. If the regularity is too low, however, arbitrarily small perturbations can destroy invariant circles of twist maps (see Takens~\cite{Tak71}, Herman~\cite{Her83}, Mather~\cite{Mat84} and Wang~\cite{Wan22}) or Lagrangian tori of Hamiltonian systems (see Cheng--Wang~\cite{CW13} and Wang~\cite{Wan14,Wan27}). 
The question of optimal regularity has led to a number of conjectures,
some published and others part of the folklore (see Herman's ICM
lecture~\cite{Her98} for related open problems).
Near the critical regularity, both proving persistence and constructing
counterexamples are particularly difficult.

In view of these results, the conclusion of Theorem~\ref{thm:one}
is \textit{unexpected} and even \textit{counterintuitive}. As \eqref{eq:conj} shows, a $C^1$
conjugacy already forces the perturbation to be continuous.
Nevertheless, for any prescribed modulus of continuity, we can choose the Fourier
blocks so that arbitrarily small perturbations in the resulting space
violate that modulus in every coordinate direction.
To our knowledge, this is the first KAM theorem in classical form that allows one, for any given modulus of continuity, to prescribe a frequency-independent Fourier support admitting perturbations that violate the prescribed modulus.

\subsection{Main result: KAM theory under merely continuous perturbations}
Lacunary Fourier series and related lacunary sequences   have been extensively studied in  dynamical systems (see Furstenberg~\cite{Fur61}, Katok~\cite{Kat01}, Herman~\cite{Her04}, Fayad--Windsor~\cite{FW07} and the first author~\cite{Ton26}), harmonic analysis (see Sidon~\cite{Sid30}, Zygmund~\cite{Zyg32}, Rudin~\cite{Rud60}, Kahane~\cite{Kah64}, Cuny--Fan~\cite{CF17} and Aistleitner--Berkes--Tichy~\cite{ABT24}), and also number theory (see Erd\H{o}s~\cite{Erd75}, Erd\H{o}s--Taylor~\cite{ET57},  Pollington~\cite{Pol79}, de~Mathan~\cite{dM80} and Peres--Schlag~\cite{PS10}).
In what follows, we combine lacunary Fourier series with KAM theory, with the main motivation arising from~\cite{Ton26}\footnote{We also drew inspiration from an unfinished manuscript on weighted Birkhoff averages dating from June 2026.}.

In our construction the gaps separate whole blocks of lattice points. Within each block all modes are allowed. Write $\mathbf e_1,\ldots,\mathbf e_n$ for the coordinate vectors. Given a sequence of nonzero integer vectors $q_j$ in a fixed finite set, positive integer carrier scales $N_j$ and radii $M_j$, set
\begin{equation}\label{eq:block}
 \mathcal S_j=\{\,\pm N_jq_j+p:\ p\in\mathbb{Z}^n,\ |p|\leqslant M_j\,\},
 \quad P_j=\sum_{k\in\mathcal S_j}p_ke_k,\quad P=\sum_{j=1}^\infty P_j .
\end{equation}
The scales below make these blocks disjoint, so each $P_j$ is determined by $P$. The vector coefficients \(p_k\) may be chosen freely throughout each block, subject only to the reality condition and the prescribed norm bound.

To quantify how irregular a perturbation on these blocks can be, we measure its oscillation along the coordinate directions. A modulus $\mu$ on $[0,1]$ is continuous and nondecreasing, with $\mu(0)=0$ and $\mu(t)>0$ for $t>0$ \cite{TL25}. Our conclusions apply in particular to subadditive or concave moduli. For $1\leqslant i\leqslant n$ let
\[
 \omega_{P,i}(t)=\sup_{|h|\leqslant t}
 \|P(\cdot+h\mathbf e_i)-P\|_{C^0}.
\]
To violate the modulus along the $i$th coordinate means that $\omega_{P,i}(t)/\mu(t)$ is unbounded as $t\to 0^+$.

\begin{theorem}\label{thm:one}
Let $n\geqslant2$ and let $\mu$ be any modulus of continuity. In \eqref{eq:block} take
$q_{kn+i}=\mathbf e_i$ for $k\in\mathbb{Z}_{\geqslant0}$ and $1\leqslant i\leqslant n$. Fix $N_0\geqslant2$ and set $M_j=N_{j-1}$ for $j\geqslant1$. Recursively set $w_j=N_{j-1}^{\,j}$ and choose any integer $N_j$ such that
\begin{equation}\label{eq:gap}
 N_j\geqslant4N_{j-1}^2,\quad
 w_j\mu\!\left(\frac{\pi}{N_j}\right)\leqslant4^{-j},\quad j\geqslant1 .
\end{equation}
Let $\mathcal X$ be the space of all real vector fields of the form
\eqref{eq:block} for which the following norm is finite:
\[
 \|P\|_{\mathcal X}=\sum_{j=1}^\infty w_j\|P_j\|_{C^0}.
\]
Then for each such fixed sequence and every frequency $\omega$ satisfying \eqref{eq:dio}, there exist $c_\omega,C_\omega>0$ such that every perturbation $P\in\mathcal X$ with $\|P\|_{\mathcal X}\leqslant c_\omega$ admits a constant modifying term $Y$ and a $C^1$ diffeomorphism $\Psi$, homotopic to the identity, satisfying \eqref{eq:conj} without a change of time. For a suitable lift of $\Psi$, we have
\begin{equation}\label{eq:bounds}
 |Y|\leqslant\|P\|_{C^0},\quad \|\Psi-\mathrm{id}\|_{C^1}\leqslant C_\omega\|P\|_{\mathcal X}.
\end{equation}
Moreover, every ball about zero in $\mathcal X$ contains a perturbation $P$ satisfying
\begin{equation}\label{eq:rough}
 \limsup_{t\to 0^+}\frac{\omega_{P,i}(t)}{\mu(t)}=+\infty,
 \quad 1\leqslant i\leqslant n .
\end{equation}
\end{theorem}

\begin{remark}
	The lacunary Fourier structure in Theorem~\ref{thm:one} allows us to reduce the regularity requirement on the perturbation to mere continuity. This is consistent with the classical low-regularity counterexamples. The arithmetic condition, however, cannot be relaxed to the same extent. Indeed, simple counterexamples for certain Liouville frequencies show that nonresonance alone does not suffice.
\end{remark}
\begin{remark}
The ideas underlying Theorem~\ref{thm:one} can also apply to Hamiltonian systems, even those with infinitely many degrees of freedom. Since such an extension would involve no essentially new ideas, we prefer to confine ourselves to the present setting for ease of exposition.
\end{remark}

We briefly explain the choice of scales. The two inequalities in \eqref{eq:gap} serve different purposes. The first separates the carrier scale $N_j$ from the envelope scale $N_{j-1}$. Increasing $N_j$ leaves the weight $w_j$ unchanged. For fixed $\delta>0$, the second inequality ensures that the ratio of the amplitude $\delta 2^{-j}/w_j$ to $\mu(\pi/N_j)$ is at least $\delta 2^j$.
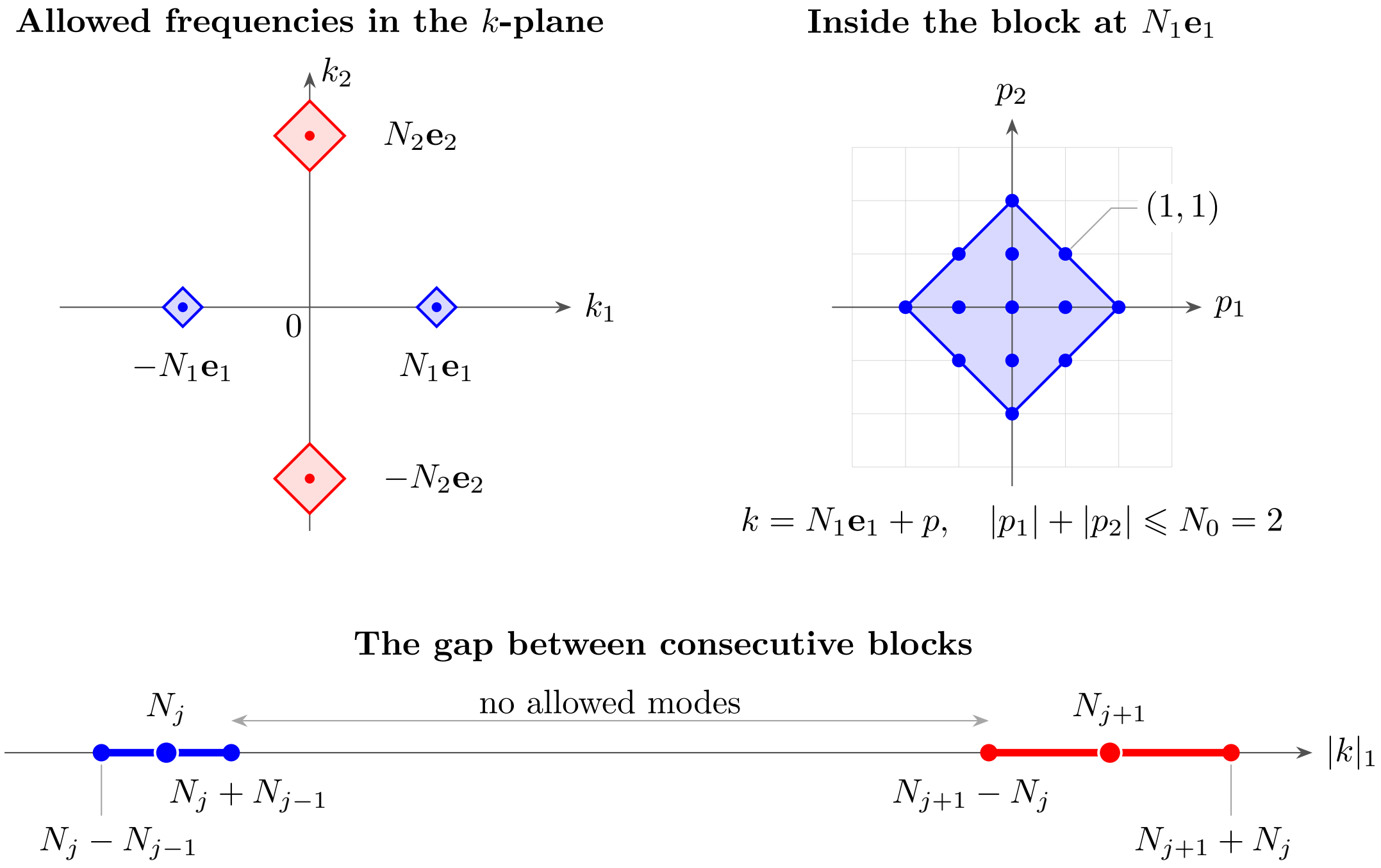
\begin{figure}[H]
\centering
\begin{tikzpicture}[x=1cm,y=1cm,>=Stealth,font=\small,
    guide/.style={draw=black!35,thin},
    axis/.style={->,draw=black!68,thin},
    first/.style={draw=blue,fill=blue!15,line width=.8pt},
    second/.style={draw=red,fill=red!13,line width=.8pt}]
  \begin{scope}[shift={(-3.65,0)}]
    \node at (0,2.93) {\textbf{Allowed frequencies in the $k$-plane}};
    \draw[axis] (-2.58,0)--(2.70,0) node[right] {$k_1$};
    \draw[axis] (0,-2.31)--(0,2.43) node[right,inner sep=3pt] {$k_2$};
    \node[below left,inner sep=2pt] at (0,0) {$0$};
    \foreach \s in {-1,1}{
      \begin{scope}[shift={(\s*1.31,0)}]
        \path[first] (0,.20)--(.20,0)--(0,-.20)--(-.20,0)--cycle;
        \fill[blue] (0,0) circle (1.45pt);
      \end{scope}
      \begin{scope}[shift={(0,\s*1.77)}]
        \path[second] (0,.36)--(.36,0)--(0,-.36)--(-.36,0)--cycle;
        \fill[red] (0,0) circle (1.45pt);
      \end{scope}
    }
    \node[below=5pt] at (1.31,-.16) {$N_1 \mathbf e_1$};
    \node[below=5pt] at (-1.31,-.16) {$-N_1 \mathbf e_1$};
    \node[right=12pt] at (.20,1.77) {$N_2 \mathbf e_2$};
    \node[right=12pt] at (.20,-1.77) {$-N_2 \mathbf e_2$};
  \end{scope}
  \begin{scope}[shift={(3.6,0)}]
    \node at (0,2.93) {\textbf{Inside the block at $N_1 \mathbf e_1$}};
    \begin{scope}[x=.55cm,y=.55cm]
      \draw[step=1,black!15,very thin] (-3,-3) grid (3,3);
      \path[first] (0,2)--(2,0)--(0,-2)--(-2,0)--cycle;
      \draw[axis] (-3.38,0)--(3.56,0) node[right] {$p_1$};
      \draw[axis] (0,-3.36)--(0,3.54) node[above] {$p_2$};
      \foreach \h/\v in {-2/0,-1/-1,-1/0,-1/1,0/-2,0/-1,0/0,0/1,0/2,1/-1,1/0,1/1,2/0}
        \fill[blue] (\h,\v) circle (2pt);
      \draw[guide] (1.1,1.1)--(1.86,1.86)--(2.35,1.86);
      \node[right,inner sep=2pt,fill=white] at (2.35,1.86) {$(1,1)$};
    \end{scope}
    \node at (0,-2.22) {$k=N_1 \mathbf e_1+p,\quad |p_1|+|p_2|\leqslant N_0=2$};
  \end{scope}
  \begin{scope}[shift={(0,-4.60)}]
    \node at (0,1.10) {\textbf{The gap between consecutive blocks}};
    \draw[axis] (-6.8,0)--(6.7,0) node[right] {$|k|_1$};
    \coordinate (leftA)  at (-5.80,0);
    \coordinate (rightA) at (-4.46,0);
    \coordinate (leftB)  at (3.36,0);
    \coordinate (rightB) at (5.86,0);
    \foreach \block/\blockcolor in {A/blue,B/red}{
      \coordinate (center\block) at ($(left\block)!.5!(right\block)$);
      \draw[\blockcolor,line width=2.2pt] (left\block)--(right\block);
      \fill[\blockcolor] (left\block) circle (2.55pt)
                         (right\block) circle (2.55pt);
      \filldraw[fill=\blockcolor,draw=white,line width=.75pt]
        (center\block) circle (3.35pt);
    }
    \node[above=4pt] at (centerA) {$N_j$};
    \node[above=4pt] at (centerB) {$N_{j+1}$};
    \draw[guide,<->] ($(rightA)+(0,.33)$)--($(leftB)+(0,.33)$)
      node[midway,above,inner sep=2pt] {no allowed modes};
    \node[below=4pt] at (rightA) {\llap{$N_j$}${}+{}$\rlap{$N_{j-1}$}};
    \node[below=4pt] at (leftB) {\llap{$N_{j+1}$}${}-{}$\rlap{$N_j$}};
    \foreach \endpoint in {leftA,rightB}
      \draw[guide] ([yshift=-3.5pt]\endpoint)--([yshift=-18.5pt]\endpoint);
    \node[below=18pt] at (leftA) {\llap{$N_j$}${}-{}$\rlap{$N_{j-1}$}};
    \node[below=18pt] at (rightB) {\llap{$N_{j+1}$}${}+{}$\rlap{$N_j$}};
  \end{scope}
\end{tikzpicture}
\caption{The first two Fourier blocks in dimension two (upper left)
	and the thirteen lattice points satisfying
	$|k-N_1\mathbf e_1|_1\leqslant N_0=2$ (upper right).
	The lower panel illustrates the gap between the ranges of $|k|_1$
	on two consecutive blocks $\mathcal S_j$ and $\mathcal S_{j+1}$.
	Only the upper right panel is drawn to scale.}
\label{fig:blocks-one}
\end{figure}

The remainder of the paper is devoted to the proof of Theorem~\ref{thm:one}, including an overview of the strategy and a formal rigorous proof.

\section{Proof of Theorem~\ref{thm:one}}
\subsection{Proof strategy: The blockwise averaging--KAM scheme}
To help the reader follow the proof, we begin by outlining our strategy.
Readers who prefer to proceed directly to the detailed proof may
return to this overview later.

We describe one step of the KAM iteration.
Suppose that the first $j-1$ Fourier blocks have been incorporated and that
\[
 \Psi_{j-1}^*V_{\nu_{j-1}}=N,\quad
 V_\nu:=\nu+\sum_{i=1}^{j-1}P_i .
\]
For this step, write $\nu_0=\nu_{j-1}$, $\Psi_0=\Psi_{j-1}$ and
$X_\nu:=V_\nu+P_j$.
We aim to find a new parameter $\nu_j$ and a coordinate transformation $\Psi_j$ such that
\[
 \Psi_j^*X_{\nu_j}=N,\quad
 D\Psi_j(x)\omega=\nu_j+\sum_{i=1}^{j}P_i(\Psi_j(x)).
\]
The difficulty is that, once $N_{j-1}$ and hence $w_j=N_{j-1}^{\,j}$ are fixed,
the second inequality in \eqref{eq:gap} may require $N_j$ to be very large
for the prescribed modulus $\mu$.
A direct application of Lemma~\ref{lem:analytic} to the pullback of $P_j$
by $\Psi_0$ on a strip of width comparable to $N_j^{-1}$ would then incur
a loss of order $N_j^{\tau+1}$, which the fixed weight $w_j$ need not offset.

To overcome this difficulty, we introduce a new \textit{blockwise averaging--KAM
scheme} that exploits the separation between the carrier scale $N_j$ and
the envelope scale $N_{j-1}$.
Indeed, the Fourier structure of the $j$th block allows us to write
\[
 P_j(x)=F_j(x,N_j\langle q_j,x\rangle),\quad
 F_j(x,\phi)=A_j^+(x)e^{i\phi}+A_j^-(x)e^{-i\phi},\quad
 \operatorname{supp}\widehat A_j^\pm\subset\{p:|p|\leqslant N_{j-1}\}.
\]
Write $m=N_j$ and $\rho=\rho_j\asymp N_{j-1}^{-1}$.
Since the envelopes $A_j^\pm$ have degree at most $N_{j-1}$, treating
$\phi$ as an independent variable allows us to bound $F_j$ on a strip
of width $\rho$ in $x$ and of fixed width in $\phi$.
By \eqref{eq:envelope} below, we may take $a_j=C\|P_j\|_{C^0}$ as the
amplitude bound on this product of strips, with $C$ independent of $N_j$.

Along $V_\nu$ the phase $\phi=m\langle q_j,x\rangle$ satisfies
$\dot\phi=m\langle q_j,V_\nu\rangle$.
Since $q_j$ is a coordinate vector and $\min_i|\omega_i|>0$,
$|\dot\phi|$ is comparable to $m$ for $\nu$ near $\omega$ and
$\|P\|_{\mathcal X}$ sufficiently small.
For a fixed integer $L\geqslant2(\tau+1)$, we apply Lemma~\ref{av:lemma}
with $L$ averaging steps in this fast phase (see Neishtadt~\cite{Nei84}).
The resulting near-identity transformation $T_\nu$ satisfies
\[
 (T_\nu)_*X_\nu=V_\nu+A_\nu+R_\nu,
\]
where
\[
 |A_\nu|_{U_{\rho/2}}+|\partial_\nu A_\nu|_{U_{\rho/2}}
 \leqslant Ca_j^2,\quad
 |R_\nu|_{U_{c/m}}\leqslant Ca_j(m\rho)^{-L}.
\]
The quadratic bound on the slow correction $A_\nu$ relies on a cancellation
at each averaging step. The oscillatory term has zero mean in the fast
phase. Crucially, the error introduced by the change of variables also
has zero fast mean to first order in the oscillatory term.
Thus the slow correction remains quadratic in $a_j$ on the wider strip
$U_{\rho/2}$. On the narrower strip $U_{c/m}$, each averaging step
reduces the bound on the oscillatory amplitude by a factor of order
$(m\rho)^{-1}$, whence the gain of $(m\rho)^{-L}$ relative to $a_j$.

To take advantage of the wider strip, we must remove the two terms \textit{separately}.
Indeed, treating them together on $U_{c/m}$ would entail a loss of order
$m^{\tau+1}$ even for the slow correction.
We therefore first apply Lemma~\ref{lem:analytic} to the pullback of $A_\nu$
by $\Psi_0$ on a strip of width comparable to $\rho$.
Denote the resulting coordinate and constant corrections by $\chi_s$ and
$\lambda(A_\nu)$, respectively.
Since $\lambda$ is Lipschitz in the $C^0$ norm (see Section~\ref{av:step}),
the bounds on $A_\nu$ and $\partial_\nu A_\nu$ ensure that, for $a_j$
sufficiently small, $\nu\mapsto\nu_0-\lambda(A_\nu)$ is a contraction
on a ball of radius $Ca_j^2$ about $\nu_0$.
We choose $\widehat\nu$ to be its fixed point
\[
 \widehat\nu=\nu_0-\lambda(A_{\widehat\nu}),
\]
so that, with $\Psi_s=\Psi_{j-1}\circ\chi_s$, we have
\[
 \Psi_s^*(V_{\widehat\nu}+A_{\widehat\nu})=N.
\]
We then set $\Phi=T_{\widehat\nu}^{-1}\circ\Psi_s$ and apply
Lemma~\ref{lem:analytic} again, now on the narrower strip, to remove the
transformed remainder.
If $\chi_f$ and $\zeta$ denote the resulting coordinate correction and
constant correction, respectively, we set
\[
 \Psi_j=\Phi\circ\chi_f,\quad \nu_j=\widehat\nu-\zeta.
\]
This yields $\Psi_j^*X_{\nu_j}=N$, which closes the $j$th step.

The two strip widths enter the estimates for $\chi_s$ and $\chi_f$
through the respective quantities
\[
 b_{s,j}=\alpha^{-1}\rho_j^{-(\tau+1)}a_j^2,\quad
 b_{f,j}=\alpha^{-1}N_j^{\tau+1}a_j(N_j\rho_j)^{-L},
 \quad \rho_j\asymp N_{j-1}^{-1}.
\]
For $2j\geqslant\tau+1$ we have $N_{j-1}^{\tau+1}\leqslant w_j^2$ and hence
$b_{s,j}\leqslant C\alpha^{-1}(w_j\|P_j\|_{C^0})^2$.
For $b_{f,j}$, the gain from averaging offsets the loss on the narrower
strip. Indeed, by $N_j\geqslant4N_{j-1}^2$ and our choice of $L$,
\[
 N_j^{\tau+1}(N_j\rho_j)^{-L}
 \leqslant C N_j^{\tau+1-L}N_{j-1}^L
 \leqslant C N_j^{\tau+1-L/2}\leqslant C.
\]
Thus $b_{f,j}\leqslant C\alpha^{-1}a_j$.
Combining the estimates for the two coordinate corrections with that
for the averaging transformation, we obtain
\[
 \begin{aligned}
 |\nu_j-\nu_{j-1}|&\leqslant
 C\bigl(a_j^2+a_j(N_j\rho_j)^{-L}\bigr),\\
 |\Psi_j-\Psi_{j-1}|_{U_{c_*/N_j}}
 +|D\Psi_j-D\Psi_{j-1}|_{U_{c_*/N_j}}
 &\leqslant C(a_j+b_{s,j}+b_{f,j}).
 \end{aligned}
\]
We treat the first $J$ blocks together by Lemma~\ref{lem:analytic},
choosing $J$ large enough for the above construction to apply to every $j>J$.
Since $\sum_{j=1}^{\infty}w_j\|P_j\|_{C^0}=\|P\|_{\mathcal X}$,
the bounds on $b_{s,j}$ and $b_{f,j}$ imply that
$\sum_{j=J+1}^{\infty}(a_j+b_{s,j}+b_{f,j})<+\infty$.
The increments are therefore summable, and $(\Psi_j-\mathrm{id},\nu_j)$ converges in
$C^1(\mathbb T^n)\times\mathbb R^n$ to
$(\Psi-\mathrm{id},\omega-Y)$.
Passing to the limit in the conjugacy relation yields the desired
time-preserving $C^1$ linearization.

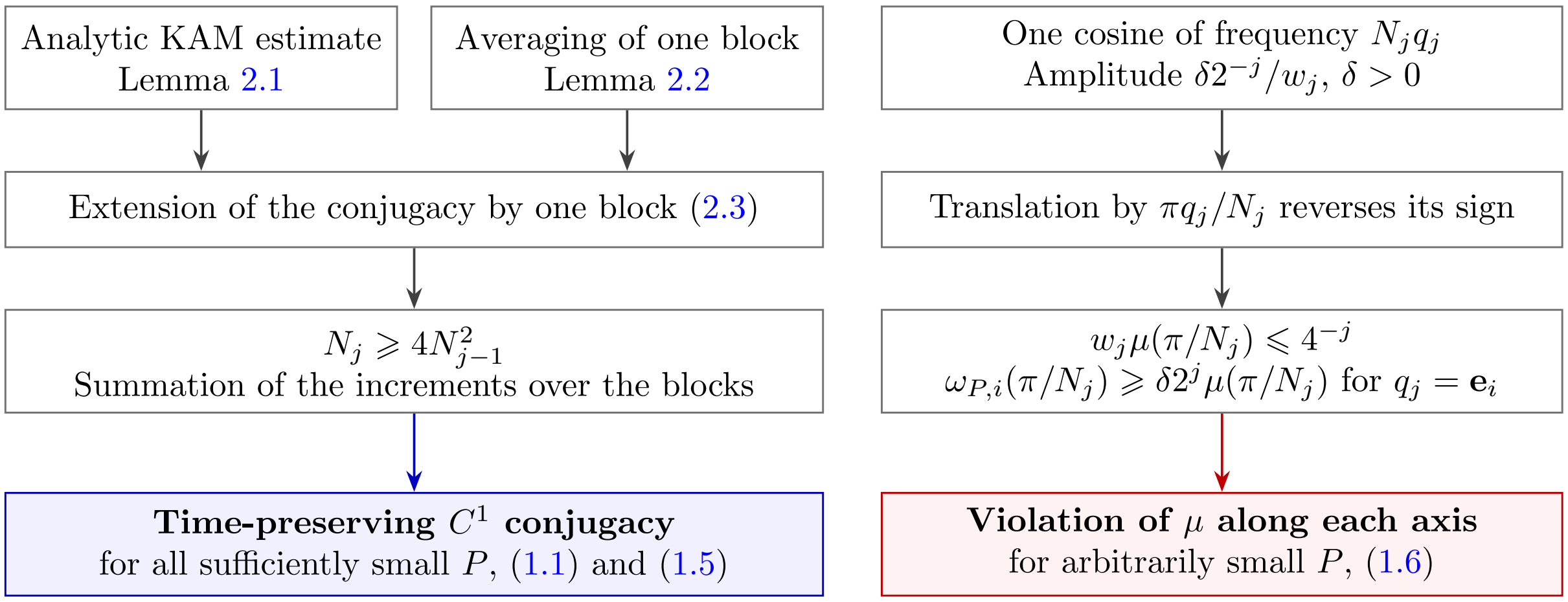
\begin{figure}[H]
\centering
\begin{tikzpicture}[x=1cm,y=1cm,font=\small,>=Stealth,
    stage/.style={align=center,inner sep=3pt,minimum height=1.05cm,
                  line width=.55pt,draw=black!55},
    leftstep/.style={stage,minimum width=8.35cm},
    rightstep/.style={stage,minimum width=6.95cm},
    link/.style={->,line width=.7pt,draw=black!75}]
  \node[stage,minimum width=4cm] (kam) at (-2.175,0)
    {Analytic KAM estimate\\Lemma~\ref{lem:analytic}};
  \node[stage,minimum width=4cm] (avg) at (2.175,0)
    {Averaging of one block\\Lemma~\ref{av:lemma}};
  \node[rightstep] (cos) at (8.25,0)
    {One cosine of frequency $N_jq_j$\\Amplitude $\delta 2^{-j}/w_j$, $\delta>0$};
  \node[leftstep,minimum height=.77cm] (extend) at (0,-1.55)
    {Extension of the conjugacy by one block~\eqref{av:increment}};
  \node[rightstep,minimum height=.77cm] (shift) at (8.25,-1.55)
    {Translation by $\pi q_j/N_j$ reverses its sign};
  \draw[link] (kam.south) -- (kam.south |- extend.north);
  \draw[link] (avg.south) -- (avg.south |- extend.north);
  \draw[link] (cos.south) -- (shift.north);
  \node[leftstep] (sum) at (0,-3.1)
    {$N_j\geqslant4N_{j-1}^2$\\Summation of the increments over the blocks};
  \node[rightstep] (osc) at (8.25,-3.1)
    {$w_j\mu(\pi/N_j)\leqslant4^{-j}$\\$\omega_{P,i}(\pi/N_j)\geqslant\delta 2^j\mu(\pi/N_j)$ for $q_j=\mathbf e_i$};
  \draw[link] (extend) -- (sum);
  \draw[link] (shift) -- (osc);
  \node[leftstep,draw=blue!75!black,fill=blue!6] (conj) at (0,-4.97)
    {\textbf{Time-preserving $C^1$ conjugacy}\\for all sufficiently small $P$, \eqref{eq:conj} and \eqref{eq:bounds}};
  \node[rightstep,draw=red!75!black,fill=red!5] (rough) at (8.25,-4.97)
    {\textbf{Violation of $\mu$ along each axis}\\for arbitrarily small $P$, \eqref{eq:rough}};
  \draw[link,blue!75!black] (sum) -- (conj);
  \draw[link,red!75!black] (osc) -- (rough);
\end{tikzpicture}
\caption{Both arguments use the same Fourier blocks, with $q_j$ cycling through $\mathbf e_1,\ldots,\mathbf e_n$.}
\label{fig:proof}
\end{figure}

The crucial point is that, once $N_{j-1}$ and hence $w_j$ have been fixed,
the above estimates for $j>J$ impose no upper bound on $N_j$.
This freedom allows us to accommodate any prescribed modulus $\mu$.
Indeed, since $\mu(t)\to0$ as $t\to0^+$, we can choose $N_j$ at each step,
independently of $\omega$, so large that
\[
 w_j\mu\left(\frac{\pi}{N_j}\right)\leqslant4^{-j}.
\]
For any $\delta>0$, taking one cosine of frequency $N_jq_j$ and amplitude
$\delta 2^{-j}/w_j$ in each block yields a perturbation $P$ of norm
$\|P\|_{\mathcal X}=\delta$.
When $q_j=\mathbf e_i$, translation by $\pi\mathbf e_i/N_j$ reverses the
sign of this cosine. Since no other block contributes to the Fourier
coefficient of the difference at $N_jq_j$, we obtain
$\omega_{P,i}(\pi/N_j)\geqslant\delta 2^{-j}/w_j
\geqslant\delta 2^j\mu(\pi/N_j)$.
As each coordinate occurs infinitely often, \eqref{eq:rough} follows.
Figure~\ref{fig:proof} summarizes how the two inequalities in \eqref{eq:gap}
enter the proof of Theorem~\ref{thm:one}.

Next, we formally enter the rigorous proof.
\subsection{An analytic KAM estimate with a modifying term}

We first quantify the dependence of the analytic KAM estimate on the strip width. For $0<r\leqslant1$, write
\[
 U_r=\{x\in\mathbb{C}^n/(2\pi\mathbb{Z})^n:|\operatorname{Im}x|_\infty<r\},
 \quad |f|_{U_r}=\sup_{U_r}|f|,
 \quad \partial_\omega u=Du\,\omega .
\]
We extend the scalar product $\langle\cdot,\cdot\rangle$ bilinearly to complex vectors. Angle brackets with a single argument denote the normalized torus mean. All strip maps below have periodic displacements from the identity and are real on the real torus for real parameter values. We take differences of torus maps using the lifts obtained by composing the near-identity lifts in the construction.
Since a change of variables $\Psi$ pulls a constant vector $z$ back to $(D\Psi)^{-1}z$, we allow for a matrix $M$ in the modifying term.

\begin{lemma}\label{lem:analytic}
Let $f$ and $M$ be a vector field and a matrix-valued function, respectively, both holomorphic on $U_r$ and real-valued on $\mathbb{T}^n$. Let $0<\alpha\leqslant1$ be a Diophantine constant for $\omega$ with exponent $\tau$. There are constants $c,C>0$ depending only on $n,\tau$ such that, if
\[
 |M-I|_{U_r}\leqslant c,\quad |f|_{U_r}\leqslant c\alpha r^{\tau+1} ,
\]
there exist $z\in\mathbb{R}^n$ and an analytic change of variables $\chi$ on $U_{r/2}$ satisfying
\[
 \chi^*(N+f-Mz)=N,\quad |z|\leqslant C|f|_{U_r},\quad
 \frac{|\chi-\mathrm{id}|_{U_{r/2}}}{r}+|D\chi-I|_{U_{r/2}}
 \leqslant C\alpha^{-1}r^{-(\tau+1)}|f|_{U_r}.
\]
\end{lemma}

\begin{proof}
For analytic $g$ on $U_r$ with $\langle g\rangle=0$, the zero-mean solution of $\partial_\omega u=g$ has Fourier coefficients $u_k=g_k/(i\langle k,\omega\rangle)$ for $k\ne0$.
To estimate $u$ and $Du$, we use the separation of the divisors.
Indeed, by \eqref{eq:dio}, any two distinct values $\langle k,\omega\rangle$ with $|k|\leqslant H$ differ by at least $\alpha(2H)^{-\tau}$.
Ordering the positive and negative values separately by their distance from zero, we obtain
\[
 \sum_{k\in\mathbb{Z}^n,\,0<|k|\leqslant H}|\langle k,\omega\rangle|^{-2}
 \leqslant 2\alpha^{-2}(2H)^{2\tau}\sum_{m=1}^{\infty}m^{-2}.
\]
To estimate the numerators $g_k$, we apply Parseval's identity on the $2^n$ translates with imaginary coordinates $\pm r'$. Letting $r'\to r^-$, we obtain
\[
 \sum_{k\in\mathbb{Z}^n}|g_k|^2 e^{2r|k|}\leqslant 2^n |g|_{U_r}^2 .
\]
Applying the separation estimate on each shell $2^{m-1}<|k|\leqslant2^m$, $m\geqslant0$, we find, for $b=0,1$ and $0<\delta<r$,
\[
 \sum_{0\ne k\in\mathbb{Z}^n}\frac{|k|^{2b}e^{-2\delta|k|}}{|\langle k,\omega\rangle|^2}
 \leqslant C\alpha^{-2}\sum_{m=0}^{\infty}2^{2(\tau+b)m}e^{-\delta2^m}
 \leqslant C\alpha^{-2}\delta^{-2(\tau+b)}.
\]
Here the last inequality uses $\tau\geqslant n-1>0$. Applying Cauchy--Schwarz to the Fourier series for $u$ and $Du$ with the preceding two bounds, we arrive at
\begin{equation}\label{eq:division}
 \frac{|u|_{U_{r-\delta}}}{\delta}+|Du|_{U_{r-\delta}}
 \leqslant C\alpha^{-1}\delta^{-(\tau+1)}|g|_{U_r}.
\end{equation}

To use \eqref{eq:division}, we choose $z_0=\langle M\rangle^{-1}\langle f\rangle$ so that $G:=f-Mz_0$ has zero mean.
Let $u$ be the zero-mean solution of $\partial_\omega u=G$ and put $H=\mathrm{id}+u$.
Since $DH\,\omega=\omega+G$, for any further correction $\xi$ in the original coordinates, we have
\[
 H^*(N+f-M(z_0+\xi))=N+f_+-M_+\xi ,
\]
where
\[
 f_+=(I+Du)^{-1}(G\circ H-G),\quad M_+=(I+Du)^{-1}(M\circ H) .
\]
As long as $|M-I|_{U_r}\leqslant1/4$, we have $|z_0|+|G|_{U_r}\leqslant C|f|_{U_r}$.
For $0<3\delta<r$, it follows from \eqref{eq:division} that $H(U_{r-3\delta})\subset U_{r-2\delta}$ provided $\alpha^{-1}\delta^{-(\tau+1)}|f|_{U_r}$ is sufficiently small.
We can thus estimate $G\circ H-G$ by $|DG|_{U_{r-2\delta}}|u|_{U_{r-3\delta}}$.
Combining Cauchy's estimate for $DG$ with \eqref{eq:division} for $u$ and $Du$ yields
\[
 |f_+|_{U_{r-3\delta}}\leqslant C\alpha^{-1}\delta^{-(\tau+1)}|f|_{U_r}^2,
 \quad |M_+-I|_{U_{r-3\delta}}\leqslant |M-I|_{U_r}
              + C\alpha^{-1}\delta^{-(\tau+1)}|f|_{U_r}.
\]

To iterate these estimates, take $r_0=r$, $\delta_m=r2^{-m}/12$ and $r_{m+1}=r_m-3\delta_m$, so that $r_m\to (r/2)^+$.
For $D=\alpha^{-1}r^{-(\tau+1)}$ and $B=2^{\tau+1}$, the successive errors $E_m=|f_m|_{U_{r_m}}$ satisfy $E_{m+1}\leqslant C_0DB^m E_m^2$.
Setting $t_m=C_0DB^{m+1}E_m$, we thus have $t_{m+1}\leqslant t_m^2$.
For $c$ small enough, $t_0\leqslant1/2$, whence $t_m\leqslant t_0^{2^m}$ and $\sum_{i=0}^m B^iDE_i\leqslant CDE_0$ at every finite stage.
Consequently $|M_{m+1}-I|_{U_{r_{m+1}}}\leqslant c+CDE_0\leqslant1/4$ upon reducing $c$.
This justifies the iteration and proves
\[
 \sum_{m=0}^{\infty}B^m D E_m\leqslant C D E_0,\quad
 \sum_{m=0}^{\infty}|z_m|\leqslant C E_0 .
\]
By \eqref{eq:division}, each $H_m$ has displacement at most $C\delta_mB^mDE_m$ and derivative increment at most $CB^mDE_m$.
To estimate the successive compositions, put $K_{-1}=\mathrm{id}$ and $K_m=H_0\circ\cdots\circ H_m$.
Since $H_i(U_{r_{i+1}})\subset U_{r_i-2\delta_i}$, the chain rule yields
\[
 |DK_m-I|_{U_{r_{m+1}}}
 \leqslant\prod_{i=0}^m(1+CB^iDE_i)-1\leqslant CDE_0 .
\]
In particular, $|DK_{m-1}|_{U_{r_m}}\leqslant2$ for $c$ sufficiently small.
For $x\in U_{r/2}$, the segment joining $x$ to $H_m(x)$ in the lift lies in the strip of width $r_m$.
Integrating $DK_{m-1}$ along this segment, we obtain
\[
 |K_m-K_{m-1}|_{U_{r/2}}
 \leqslant 2|H_m-\mathrm{id}|_{U_{r_{m+1}}}
 \leqslant C\delta_m B^mDE_m .
\]
Summing over $m$ and using $\delta_m\leqslant r$, we conclude that $K_m$ converges uniformly on $U_{r/2}$ to an analytic map $\chi$ with $|\chi-\mathrm{id}|_{U_{r/2}}\leqslant CrDE_0$ and $|D\chi-I|_{U_{r/2}}\leqslant CDE_0$.

It remains to identify the field conjugated by $\chi$. Iterating the pullback identity, we find
\[
 K_m^*\left(N+f-M\sum_{i=0}^m z_i\right)=N+f_{m+1}.
\]
Since $K_m(U_{r/2})\subset U_{r-2\delta_0}$ and $DK_m\to D\chi$ uniformly on compact substrips, we may pass to the limit to obtain $\chi^*(N+f-Mz)=N$ with $z=\sum_{i=0}^\infty z_i$.
Finally, $\chi-\mathrm{id}$ is periodic and has Lipschitz constant less than one on the real torus.
Thus the lift of $\chi$ is invertible by contraction, and $\chi$ restricts to a diffeomorphism of $\mathbb{T}^n$.

This completes the proof of Lemma~\ref{lem:analytic}.
\end{proof}

\subsection{Averaging over a single fast phase}

Before applying Lemma~\ref{lem:analytic} on the narrow strip associated with a new block, we reduce its oscillatory part by averaging.
Indeed, factoring $e_{N_jq_j}$ and $e_{-N_jq_j}$ out of the two parts of $P_j$ in Theorem~\ref{thm:one} leaves trigonometric polynomials of degree at most $N_{j-1}$.
Thus a single fast phase $\phi=N_j\langle q_j,x\rangle$ suffices for the whole block.

To average along the field formed by the preceding blocks, write $V_\nu=\nu+P^{\rm old}$, where $P^{\rm old}$ is their sum, and set
\[
 Q=\{\mathbf e_1,\ldots,\mathbf e_n\},\quad
 m_0=\min_{1\leqslant i\leqslant n}|\omega_i|>0 .
\]
By \eqref{eq:dio}, $m_0\geqslant\alpha$. Hence for $|P^{\rm old}|_{U_\rho}$ sufficiently small and $\nu$ in a small complex neighborhood of $\omega$, we have
\[
 |V_\nu|_{U_\rho}\leqslant C,\quad
 |\langle q,V_\nu(x)\rangle|\geqslant \frac{m_0}{2},\quad x\in U_\rho,\quad q\in Q .
\]
Along $V_\nu$ the phase $\phi=m\langle q,x\rangle$ thus satisfies $|\dot\phi|\geqslant m\,m_0/2$.
We treat $\phi$ as independent of $x$. Write $|\cdot|_{\rho,\sigma}$ for the supremum norm on $U_\rho\times\{|\operatorname{Im}\phi|<\sigma\}$ and $\langle\cdot\rangle_\phi$ for the normalized average in $\phi$ at fixed $x$.

\begin{lemma}\label{av:lemma}
Let $F(x,\phi)$ be a holomorphic vector-valued function independent of $\nu$, real on real arguments and $2\pi$-periodic in each variable, with $\langle F\rangle_\phi=0$. Fix $q\in Q$, $\sigma>0$, an integer $L\geqslant1$ and an integer $m\geqslant1$. Suppose $|F|_{\rho,\sigma}\leqslant a$ and $0<\rho\leqslant1$.
Assume that $a$ is sufficiently small and $m\rho$ sufficiently large.
Then for real $\nu$ in the above neighborhood, the field $X_\nu(x)=V_\nu(x)+F(x,m\langle q,x\rangle)$ admits a real-analytic change of variables $T_\nu$ such that
\begin{equation}\label{av:normal}
 (T_\nu)_*X_\nu=V_\nu+A_\nu+R_\nu .
\end{equation}
On a fixed smaller complex neighborhood, $A_\nu$, $R_\nu$ and $T_\nu^{\pm1}$ are holomorphic in $\nu$ and satisfy
\begin{align*}
 |A_\nu|_{U_{\rho/2}}+|\partial_\nu A_\nu|_{U_{\rho/2}}&\leqslant Ca^2,
 & |R_\nu|_{U_{c/m}}&\leqslant Ca(m\rho)^{-L},\\
 m|T_\nu^{\pm1}-\mathrm{id}|_{U_{c/m}}+|DT_\nu^{\pm1}-I|_{U_{c/m}}&\leqslant Ca .
\end{align*}
The constants depend only on $L,\sigma,Q$, the parameter neighborhoods and the bounds on $V_\nu$ and $1/\langle q,V_\nu\rangle$. In particular, they are independent of $a$, $m$ and $\rho$.
\end{lemma}

\begin{proof}
If $a=0$, take $T_\nu=\mathrm{id}$ and $A_\nu=R_\nu=0$.
For $a>0$, we suppress $\nu$ and write $X=V+F$, $v=\langle q,V\rangle$ and $f=\langle q,F\rangle$.
Since $q$ is a coordinate vector, $|f|_{\rho,\sigma}\leqslant a$ and hence $|v+f|\geqslant m_0/2-a\geqslant m_0/4$ for $a$ sufficiently small.
Along the perturbed field we have $\dot\phi=m(v+f)$. We therefore seek a change $y=x+m^{-1}U(x,\phi)$ for which $X+(v+f)U_\phi=b(x)$ is independent of $\phi$.
The periodicity of $U$ determines $b$, and we choose $U$ to have zero mean. Thus
\[
 b=\frac{\langle X/(v+f)\rangle_\phi}{\langle1/(v+f)\rangle_\phi},
 \quad U_\phi=\frac{b-X}{v+f},\quad \langle U\rangle_\phi=0 .
\]
The denominator in $b$ is bounded away from zero since $|v\langle1/(v+f)\rangle_\phi-1|\leqslant|f/(v+f)|_{\rho,\sigma}\leqslant1/2$.
By construction $\langle(b-X)/(v+f)\rangle_\phi=0$, so the required periodic primitive exists.
Using $\langle F\rangle_\phi=0$ to cancel the linear term in $b-V$, we obtain
\[
 b-V=-\frac{\langle Ff/[v(v+f)]\rangle_\phi}{\langle1/(v+f)\rangle_\phi},
 \quad |b-V|\leqslant Ca^2,\quad |U|+|U_\phi|\leqslant Ca.
\]
The last bound follows by taking the zero-mean primitive on each horizontal line of the fast strip.

We now change the phase along with $x$ so as to preserve the original graph. With $\eta=1/m$, the transformation
\[
 (y,\psi)=(x+\eta U,\phi+\langle q,U\rangle)
\]
preserves $\phi-m\langle q,x\rangle$. Along the lifted field $(X,m\langle q,X\rangle)$, the equation for $U$ now yields
\[
 \dot y=X+U_\phi\langle q,X\rangle+\eta D_xU\,X=b(x)+\eta D_xU\,X.
\]
To express the right-hand side in the new variables, we invert the change on slightly smaller strips, reserving a fixed fraction of each width for each of the $L$ steps.
By Cauchy's estimate, $|D_xU|\leqslant Ca/\rho$ there, so in the norm $\max\{m|\Delta x|,|\Delta\phi|\}$ the derivative of the displacement is bounded by $Ca(1+(m\rho)^{-1})$.
Since the two displacements are at most $Ca/m$ and $Ca$, respectively, the inverse exists by contraction within the reserved margins.
Writing $(x,\phi)$ for the inverse image of $(y,\psi)$ and using $|Db|\leqslant C/\rho$, we find
\[
 \dot y=b(y)+E(y,\psi),\quad
 E=b(x)-b(y)+\eta D_xU(x,\phi)X(x,\phi),\quad
 |E|\leqslant \frac{Ca}{m\rho}.
\]

The bound for $E$ is linear in $a$. To retain the quadratic bound for the slow correction, we must show that the linear term in $E$ has zero fast mean.
Keeping the slow field $V$ fixed, we replace $F$ by $tF$.
For a sufficiently small fixed $a_*>0$ and $0<a\leqslant a_*$, the contraction is uniform for $|t|\leqslant a_*/a$.
Hence the inverse and $E(t)$ depend holomorphically on $t$.
At $t=0$ the change is the identity, so $E(0)=0$, while the formula for $b-V$ implies $\partial_t b|_{t=0}=0$.
Writing $W=\partial_t U|_{t=0}$, we have $\langle W\rangle_\phi=0$ and, at fixed $(y,\psi)$, $\partial_t x|_{t=0}=-\eta W$.
Differentiating the expression for $E$ now yields
\[
 \left.\partial_t E\right|_{t=0}=\eta(D_xW\,V-DV\,W),\quad
 \big\langle\left.\partial_t E\right|_{t=0}\big\rangle_\psi=0.
\]
Thus $\langle E(t)\rangle_\psi$ vanishes to at least second order at the origin.
Applying the maximum modulus principle to $\langle E(t)\rangle_\psi/t^2$ yields
\[
 |\langle E(1)\rangle_\psi|
 \leqslant \left(\frac{a}{a_*}\right)^2
 \sup_{|t|\leqslant a_*/a}|E(t)|
 \leqslant \left(\frac{a}{a_*}\right)^2\frac{Ca_*}{m\rho}
 \leqslant \frac{Ca^2}{m\rho}.
\]

Since $\dot\psi=m\langle q,\dot y\rangle$, the transformed system has the same form once we absorb $\langle E\rangle_\psi$, the normalized average of $E$ in $\psi$ with $y$ fixed, into the slow field.
Starting with $V_0=V_\nu$ and $F_0=F$, we thus set
\[
 V_{i+1}=b_i+\langle E_i\rangle_\psi,\quad
 F_{i+1}=E_i-\langle E_i\rangle_\psi,\quad 0\leqslant i<L ,
\]
where $b_i$ and $E_i$ are obtained from $V_i$ and $F_i$ by the preceding construction.
In the variation argument at step $i$ we keep $V_i$ fixed and replace $F_i$ by $tF_i$.

For $0\leqslant i\leqslant L$, take $\rho_i=\rho(1-i/(2L))$ and $\sigma_i=\sigma(1-i/(2L))$.
Denote by $a_i'$ the supremum of $|F_i|_{\rho_i,\sigma_i}$ over the original parameter neighborhood.
To use the same constants at every step, we allow $|V_i|_{U_{\rho_i}}$ to exceed the original bound for $|V_\nu|_{U_\rho}$ by at most one and require $|\langle q,V_i\rangle|\geqslant m_0/4$.
With $a_*\leqslant m_0/12$, we then have $|v_i+t f_i|\geqslant m_0/4-a_*$ and $|t f_i/(v_i+t f_i)|\leqslant1/2$ whenever $|t|a_i'\leqslant a_*$, where $v_i=\langle q,V_i\rangle$ and $f_i=\langle q,F_i\rangle$.
As long as these bounds on $V_i$ hold, the estimates for $b_i-V_i$, $E_i$ and its fast mean imply
\[
 a_{i+1}'\leqslant\frac{C}{m\rho}a_i',\quad
 |V_{i+1}-V_i|_{U_{\rho_{i+1}}}\leqslant C(a_i')^2 .
\]
If $a_i'=0$, we take the changes from step $i$ onwards to be the identity.

To verify the bounds on the slow fields, take $m\rho$ so large that $C/(m\rho)\leqslant1/2$.
Then $a_i'\leqslant 2^{-i}a$ since $a_0'\leqslant a$.
Summing the slow corrections through any stage $1\leqslant h\leqslant L$ yields
\[
 |V_h-V_\nu|_{U_{\rho_h}}
 \leqslant C\sum_{i=0}^{h-1}(a_i')^2
 \leqslant\frac{4C}{3}a^2<\min\left\{1,\frac{m_0}{4}\right\}
\]
for $a$ sufficiently small. Since $q$ is a coordinate vector, this preserves both bounds on $V_h$ and justifies the iteration.
In particular, $A_\nu=V_L-V_\nu$ satisfies $|A_\nu|_{U_{\rho/2}}\leqslant Ca^2$.
By holomorphic dependence on $\nu$, Cauchy's estimate on a smaller parameter neighborhood yields the same quadratic bound for $\partial_\nu A_\nu$.

Restricting the final oscillatory term to $\psi=m\langle q,y\rangle$ on $U_{c/m}$ with $c<\sigma/2$, we obtain $|R_\nu|_{U_{c/m}}\leqslant a_L'\leqslant Ca(m\rho)^{-L}$.
The composition of the changes restricted to the corresponding graphs defines $T_\nu$.
Since $\sum_{i=0}^{L-1}a_i'\leqslant 2a$, the total displacements in $x$ and in the phase are bounded by $Ca/m$ and $Ca$, respectively, for both the forward and the inverse compositions.
Taking $c+Ca<\sigma/2$ and $(c+Ca)/m<\rho/2$ therefore keeps all intermediate points in the reserved strips.
On each graph the spatial derivative of the displacement is $m^{-1}D_xU+U_\phi\otimes q$, of norm at most $Ca_i'$ at step $i$.
The same bound holds for the derivative of the inverse displacement, so the chain rule proves the asserted estimates for $T_\nu^{\pm1}$.

This completes the proof of Lemma~\ref{av:lemma}.
\end{proof}

\subsection{Extension of the conjugacy by one Fourier block}\label{av:step}

Suppose that the field formed by the preceding blocks has already been linearized, so that $\Psi_0^*V_{\nu_0}=N$ for a change of variables $\Psi_0$ analytic on $U_\rho$ with $|D\Psi_0-I|_{U_\rho}$ sufficiently small.
Assume that $\nu_0$ lies in the real slice of the smaller parameter neighborhood in Lemma~\ref{av:lemma}, at a fixed positive distance from its boundary.
To incorporate the new block, we apply Lemma~\ref{lem:analytic} first to the slow correction $A_\nu$ in \eqref{av:normal} and then to the remainder $R_\nu$.
The corresponding estimates on strips of widths comparable to $\rho$ and $1/m$ involve, respectively,
\[
 b_s=\alpha^{-1}\rho^{-(\tau+1)}a^2,\quad
 b_f=\alpha^{-1}m^{\tau+1}a(m\rho)^{-L}.
\]
If $a+b_s+b_f$ is small and $m\rho$ is large, we shall find $\nu_+$ and $\Psi_+$ such that $\Psi_+^*X_{\nu_+}=N$ and
\begin{equation}\label{av:increment}
\begin{aligned}
 |\nu_+-\nu_0|&\leqslant C\bigl(a^2+a(m\rho)^{-L}\bigr),\\
 |\Psi_+-\Psi_0|_{U_{c_*/m}}+|D\Psi_+-D\Psi_0|_{U_{c_*/m}}
 &\leqslant C(a+b_s+b_f).
\end{aligned}
\end{equation}
Here $c_*>0$ is independent of both $m$ and the preceding width $\rho$.

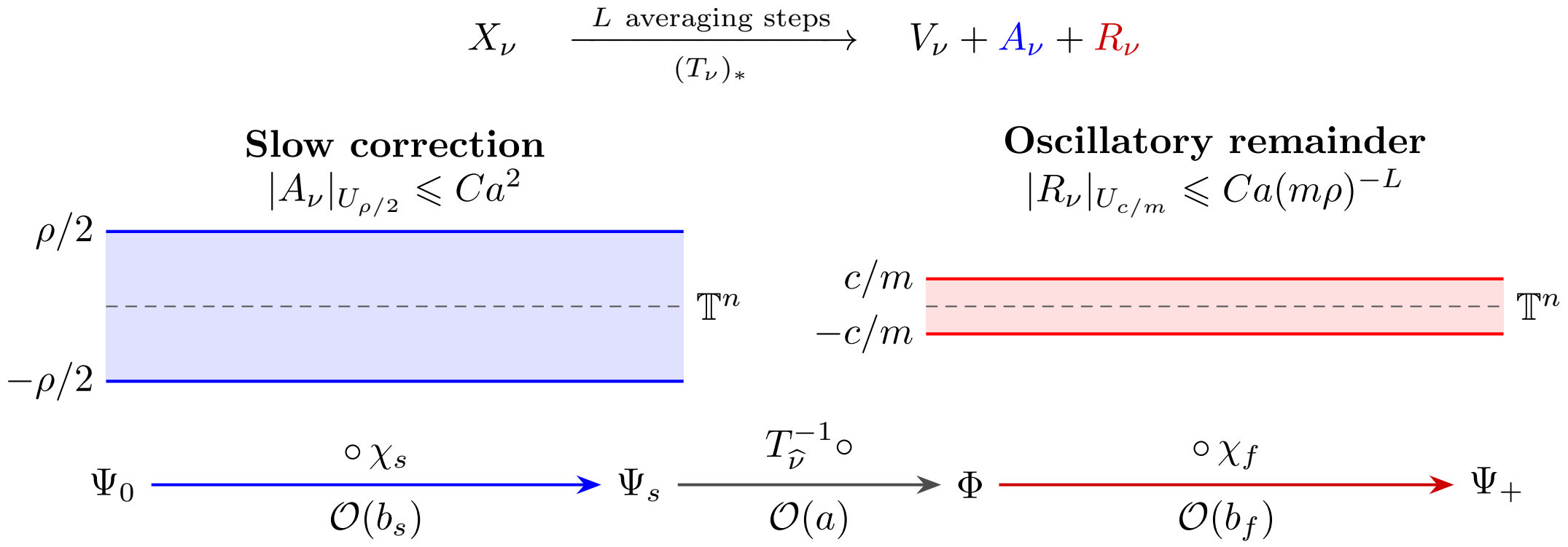
\begin{figure}[H]
\centering
\begin{tikzpicture}[x=1cm,y=1cm,>=Stealth,font=\small,
    change/.style={->,line width=.75pt},
    real/.style={draw=black!65,thin,densely dashed}]
  \node at (0,2.37) {$\displaystyle
    X_\nu\quad\xrightarrow[\ (T_\nu)_*\ ]{\ L\ \text{averaging steps}\ }\quad
    V_\nu+{\color{blue}A_\nu}+{\color{red!80!black}R_\nu}$};

  \foreach \offset/\heightstrip/\tint/\widthlabel in
    {-3.72/.68/blue/{\rho/2},3.72/.25/red/{c/m}}{
    \begin{scope}[shift={(\offset,0)}]
      \fill[\tint!12] (-2.62,-\heightstrip) rectangle (2.62,\heightstrip);
      \foreach \sign in {-1,1}
        \draw[\tint,line width=.8pt] (-2.62,\sign*\heightstrip)--(2.62,\sign*\heightstrip);
      \draw[real] (-2.62,0)--(2.62,0);
      \node[left,inner sep=3pt] at (-2.62,\heightstrip) {$\widthlabel$};
      \node[left,inner sep=3pt] at (-2.62,-\heightstrip) {$-\widthlabel$};
      \node[right,inner sep=3pt] at (2.62,0) {$\mathbb{T}^n$};
    \end{scope}
  }
  \node at (-3.72,1.48) {\textbf{Slow correction}};
  \node at ( 3.72,1.48) {\textbf{Oscillatory remainder}};
  \node at (-3.72,1.03) {$|A_\nu|_{U_{\rho/2}}\leqslant Ca^2$};
  \node at ( 3.72,1.03) {$|R_\nu|_{U_{c/m}}\leqslant Ca(m\rho)^{-L}$};

  \node (old)   at (-6.28,-1.62) {$\Psi_0$};
  \node (slow)  at (-1.50,-1.62) {$\Psi_s$};
  \node (pull)  at ( 1.50,-1.62) {$\Phi$};
  \node (next)  at ( 6.28,-1.62) {$\Psi_+$};
  \draw[change,blue] (old)--(slow)
    node[midway,above,text=black] {$\circ\,\chi_s$}
    node[midway,below,text=black] {$\mathcal{O}(b_s)$};
  \draw[change,black!70] (slow)--(pull)
    node[midway,above,text=black] {$T_{\widehat{\nu}}^{-1}\circ$}
    node[midway,below,text=black] {$\mathcal{O}(a)$};
  \draw[change,red!80!black] (pull)--(next)
    node[midway,above,text=black] {$\circ\,\chi_f$}
    node[midway,below,text=black] {$\mathcal{O}(b_f)$};
\end{tikzpicture}
\caption{The strips for $A_\nu$ and $R_\nu$ in one complex coordinate. The bounds below the arrows give the three contributions to the derivative estimate in \eqref{av:increment}.}
\label{fig:two-strips}
\end{figure}

If we treated $A_\nu$ and $R_\nu$ together on $U_{c/m}$, Lemma~\ref{lem:analytic} would entail a loss of order $m^{\tau+1}$ even for $A_\nu$.
To take advantage of the wider strip $U_{\rho/2}$, we therefore linearize $V_\nu+A_\nu$ before composing with $T_\nu^{-1}$ (see Figure~\ref{fig:two-strips}).

We first fix the slow correction $S=A_\nu$ at a real parameter $\nu$ near $\nu_0$. Allowing for a constant correction $\lambda$ in the original coordinates, we have
\[
 \Psi_0^*(V_{\nu_0}+S-\lambda)
 =N+(D\Psi_0)^{-1}(S\circ\Psi_0)-(D\Psi_0)^{-1}\lambda .
\]
To estimate the pullback of $S$, recall that a strip map $G$ real on the real torus satisfies
\[
 |\operatorname{Im}G(x+iy)|_\infty
 \leqslant |y|_\infty+\int_0^1 |(DG(x+ity)-I)y|_\infty\,dt
 \leqslant \bigl(1+\sqrt n\,|DG-I|_{U_r}\bigr)|y|_\infty
\]
for $x\in\mathbb{T}^n$ and $|y|_\infty<r$.
Applying this estimate to $\Psi_0$, we have $\Psi_0(U_{\rho/4})\subset U_{\rho/2}$ and hence $|(D\Psi_0)^{-1}(S\circ\Psi_0)|_{U_{\rho/4}}\leqslant Ca^2$.
Since $b_s$ is small, Lemma~\ref{lem:analytic} applies on $U_{\rho/4}$ with $M=(D\Psi_0)^{-1}$ and yields a constant $\lambda(S)$ and a map $\Psi_s=\Psi_0\circ\chi_s$ such that
\[
 D\Psi_s\,\omega=(V_{\nu_0}+S-\lambda(S))\circ\Psi_s,\quad
 |\lambda(S)|\leqslant C|S|_{U_{\rho/2}},\quad
 \frac{|\chi_s-\mathrm{id}|_{U_{\rho/8}}}{\rho}+|D\chi_s-I|_{U_{\rho/8}}\leqslant Cb_s.
\]
For $b_s$ sufficiently small, $\chi_s(U_{\rho/8})\subset U_{\rho/4}$. The chain rule and Cauchy's estimate $|D^2\Psi_0|_{U_{\rho/4}}\leqslant C/\rho$ therefore imply
\[
 \frac{|\Psi_s-\Psi_0|_{U_{\rho/8}}}{\rho}+|D\Psi_s-D\Psi_0|_{U_{\rho/8}}\leqslant Cb_s.
\]

The corrected field $V_{\nu_0}+A_\nu-\lambda(A_\nu)$ coincides with $V_\nu+A_\nu$ precisely when $\nu=\nu_0-\lambda(A_\nu)$.
To solve this fixed point equation, we estimate the dependence of $\lambda$ on $S$.
For two choices $S_i$ with conjugacies $\Psi_i$ and corrections $\lambda_i$, set $J=\Psi_1^{-1}\circ\Psi_2$ and $M=(D\Psi_1\circ J)^{-1}$ on the real torus.
Comparing the two conjugacy equations at $J(x)$ and $x$, respectively, we find
\[
 DJ\,\omega=\omega+M\bigl[(S_2-S_1)\circ\Psi_2-(\lambda_2-\lambda_1)\bigr].
\]
Since $J-\mathrm{id}$ is periodic, we have $\langle DJ\rangle=I$. Averaging the equation for $J$, we obtain
\[
 \lambda_2-\lambda_1
 =\langle M\rangle^{-1}\big\langle M\big[(S_2-S_1)\circ\Psi_2\big]\big\rangle .
\]
As $M$ is close to $I$, the inverse of $\langle M\rangle$ is uniformly bounded. It follows that
\[
 |\lambda_2-\lambda_1|\leqslant C\|S_2-S_1\|_{C^0}.
\]
In particular, taking $S_1=S_2$ shows that $\lambda(S)$ is independent of the choice of the near-identity conjugacy.
Thus no estimate on the parameter dependence of the conjugacy is needed.
For $a$ sufficiently small, the closed real ball of radius $Ca^2$ about $\nu_0$ lies in the prescribed parameter neighborhood.
Combining the estimates for $\lambda$ with those for $A_\nu$ and $\partial_\nu A_\nu$ in Lemma~\ref{av:lemma}, we see that $\nu\mapsto\nu_0-\lambda(A_\nu)$ maps this ball into itself and has Lipschitz constant at most $Ca^2<1$.
At the fixed point $\widehat{\nu}$, we have $\Psi_s^*(V_{\widehat{\nu}}+A_{\widehat{\nu}})=N$.

It remains to remove $R_{\widehat{\nu}}$. Since $X_{\widehat{\nu}-\zeta}=X_{\widehat{\nu}}-\zeta$ in the original coordinates, we can keep $\Phi=T_{\widehat{\nu}}^{-1}\circ\Psi_s$ fixed while correcting the parameter.
Indeed, the definition of $\Phi$ and \eqref{av:normal} imply
\[
 \Phi^*X_{\widehat{\nu}-\zeta}
 =\Psi_s^*\bigl((T_{\widehat{\nu}})_*X_{\widehat{\nu}}\bigr)-(D\Phi)^{-1}\zeta
 =N+\widetilde R-(D\Phi)^{-1}\zeta ,
\]
where $\widetilde R=(D\Psi_s)^{-1}(R_{\widehat{\nu}}\circ\Psi_s)$.
Fix $0<c'<c/2$. For $m\rho$ sufficiently large, $U_{c'/m}$ lies in the strip on which $D\Psi_s$ is close to $I$.
As before, it follows that $\Psi_s(U_{c'/m})\subset U_{c/m}$.
By Lemma~\ref{av:lemma}, $|\widetilde R|_{U_{c'/m}}\leqslant Ca(m\rho)^{-L}$ and $(D\Phi)^{-1}$ is close to $I$ on $U_{c'/m}$.
Since $b_f$ is small, applying Lemma~\ref{lem:analytic} on this narrower strip yields $\Psi_+=\Phi\circ\chi_f$ and $\nu_+=\widehat{\nu}-\zeta$, with
\[
 |\zeta|\leqslant Ca(m\rho)^{-L},\quad
 m|\chi_f-\mathrm{id}|_{U_{c'/(2m)}}+|D\chi_f-I|_{U_{c'/(2m)}}\leqslant Cb_f.
\]
Now fix $0<c_*\leqslant c'/4$.
For $b_f$ small, the bound on $\chi_f-\mathrm{id}$ gives $\chi_f(U_{c_*/m})\subset U_{c'/(2m)}$, where $|D^2\Phi|\leqslant Cm$ by Cauchy's estimate.
Hence the chain rule yields
\[
 m|\Psi_+-\Phi|_{U_{c_*/m}}+|D\Psi_+-D\Phi|_{U_{c_*/m}}
 \leqslant C\bigl(m|\chi_f-\mathrm{id}|_{U_{c_*/m}}+|D\chi_f-I|_{U_{c_*/m}}\bigr)\leqslant Cb_f.
\]
Combining this with $m|\Phi-\Psi_s|_{U_{c_*/m}}+|D\Phi-D\Psi_s|_{U_{c_*/m}}\leqslant Ca$ and the estimate for $\Psi_s-\Psi_0$, we obtain the second inequality in \eqref{av:increment}.
The first follows from $\nu_+=\widehat{\nu}-\zeta$ and the bounds on $\widehat{\nu}-\nu_0$ and $\zeta$.

\subsection{Convergence and the prescribed modulus}

\begin{proof}[Proof of Theorem~\ref{thm:one}]
Since $w_j$ is fixed once $N_{j-1}$ is chosen and $\mu(t)\to 0$ as $t\to 0^+$, we can choose $N_j$ satisfying \eqref{eq:gap} at each step.
Fix any such sequence and put $\varepsilon=\|P\|_{\mathcal X}$.
To iterate \eqref{av:increment}, we first need to bound the amplitude in Lemma~\ref{av:lemma} in terms of $\|P_j\|_{C^0}$ uniformly in $N_j$.
For this purpose we separate the two parts of the block before extending their envelopes to a complex strip.
Writing $\ell=N_{j-1}$, $m=N_j$ and $q=q_j$, we have by \eqref{eq:block}
\[
 P_j(x)=F_j(x,m\langle q,x\rangle),\quad
 F_j(x,\phi)=A_+(x)e^{i\phi}+A_-(x)e^{-i\phi},\quad
 \operatorname{supp}\widehat A_\pm\subset\{p:|p|\leqslant\ell\}.
\]
Fix $0<c_0\leqslant1$ and $\sigma>0$. To estimate the envelopes $A_\pm$ uniformly in $m$, choose $\chi\in C_c^\infty(\mathbb{R}^n)$ equal to one on $|\xi|_1\leqslant1$ and supported in $|\xi|_1<2$.
Since $m\geqslant4\ell^2$, the multipliers $\chi((k\mp mq)/\ell)$ isolate the two parts of $P_j$.
After shifting the centers to the origin, we estimate the translated envelopes $A_\pm(\cdot+iy)$ by observing that, for $\ell|y|_\infty\leqslant c_0$, the functions
\[
 \xi\longmapsto\chi(\xi)e^{-\ell\langle\xi,y\rangle}
\]
have common compact support and uniformly bounded derivatives of every fixed order.
Integration by parts therefore bounds the $L^1(\mathbb{R}^n)$ norms of their inverse Fourier transforms uniformly.
With convolution taken with respect to normalized Haar measure, the shifted multipliers yield
\[
 K_{\ell,y}=\sum_{p\in\mathbb{Z}^n}\chi\!\left(\frac{p}{\ell}\right)e^{-\langle p,y\rangle}e_p,\quad
 A_\pm(\cdot+iy)=K_{\ell,y}*(e_{\mp mq}P_j).
\]
Periodizing the rescaled inverse Fourier transforms above, we obtain $\|K_{\ell,y}\|_{L^1}\leqslant C$ uniformly for $\ell|y|_\infty\leqslant c_0$.
Since $|e_{\mp mq}|=1$ on the real torus, it follows that
\[
 \|A_\pm(\cdot+iy)\|_{C^0}\leqslant C\|P_j\|_{C^0}.
\]
Using these bounds and $|e^{\pm i\phi}|\leqslant e^\sigma$ for $|\operatorname{Im}\phi|<\sigma$, we obtain
\begin{equation}\label{eq:envelope}
 |F_j|_{c_0/\ell,\sigma}\leqslant C\|P_j\|_{C^0}.
\end{equation}
On the preceding blocks we already have $|k|\leqslant2\ell$, so the same argument with a cutoff at $2\ell$ yields
\[
 \left|\sum_{i=1}^{j-1}P_i\right|_{U_{c_0/\ell}}
 \leqslant C\sum_{i=1}^{j-1}\|P_i\|_{C^0}\leqslant C\varepsilon .
\]

With $a_j=C\|P_j\|_{C^0}$ as in \eqref{eq:envelope} and $c_j=w_j\|P_j\|_{C^0}$, we can now estimate $b_s$ and $b_f$ in Section~\ref{av:step}.
For the constants in these estimates to be independent of $j$, we first fix the parameter neighborhoods and uniform bounds on the slow field.
Indeed, put $d=m_0/16$ and take $\varepsilon$ so small that $C\varepsilon\leqslant m_0/4$ in the preceding strip estimate.
For $\nu\in B_{4d}(\omega)$ and $V_\nu=\nu+\sum_{i=1}^{j-1}P_i$, we then have on $U_{c_0/\ell}$
\[
 |V_\nu|\leqslant|\omega|+\frac{m_0}{2},\quad
 |\langle q,V_\nu\rangle|\geqslant m_0-|\nu-\omega|-C\varepsilon\geqslant\frac{m_0}{2}.
\]
We may thus use $B_{4d}(\omega)$ and $B_{2d}(\omega)$ as the two complex parameter neighborhoods in Lemma~\ref{av:lemma}.

The two corrections impose different requirements on the scales.
For the slow correction, the weight $w_j=\ell^j$ dominates $\ell^{(\tau+1)/2}$ once $j\geqslant(\tau+1)/2$.
For the oscillatory remainder, we fix an integer $L\geqslant2(\tau+1)$ and use $\ell^L\leqslant m^{L/2}$ by \eqref{eq:gap}.
With this choice of $L$, fix $c_*$ as in \eqref{av:increment}, decreasing it if necessary so that $2c_*\leqslant\min\{c_0,1\}$.
At step $j$ we take $\rho=c_*/N_{j-1}=c_*/\ell$, so that the strip $U_{c_*/N_j}$ in \eqref{av:increment} is precisely the initial strip for step $j+1$.
The definitions of $b_s$ and $b_f$ then give, for $j\geqslant(\tau+1)/2$,
\begin{align*}
 b_{s,j}&\leqslant C\alpha^{-1}\ell^{\tau+1} a_j^2
          \leqslant C\alpha^{-1}c_j^2,\\
 b_{f,j}&\leqslant C\alpha^{-1}m^{\tau+1-L}\ell^L a_j
          \leqslant C\alpha^{-1}m^{\tau+1-L/2}a_j
          \leqslant C\alpha^{-1}a_j .
\end{align*}
Since $m\rho\geqslant4c_*\ell\to+\infty$, we may fix an integer $J\geqslant(\tau+1)/2$ so that $m\rho$ is sufficiently large for Lemma~\ref{av:lemma} and \eqref{av:increment} whenever $j>J$.

We treat the first $J$ blocks together to start the iteration.
Indeed, applying the preceding strip estimate with $j=J+1$, we find
\[
 \left|\sum_{i=1}^{J}P_i\right|_{U_{2c_*/N_J}}\leqslant C\varepsilon .
\]
We therefore require $C\varepsilon\leqslant c\alpha(2c_*/N_J)^{\tau+1}$.
Lemma~\ref{lem:analytic} then applies with $M=I$ and yields $\nu_J=\omega-z$ and $\Psi_J$ satisfying
\[
 D\Psi_J\,\omega=\nu_J+\left(\sum_{i=1}^JP_i\right)\circ\Psi_J,\quad
 |\Psi_J-\mathrm{id}|_{U_{c_*/N_J}}+|D\Psi_J-I|_{U_{c_*/N_J}}\leqslant C_J\varepsilon .
\]
Here $C_J$ may depend on $\omega,\alpha,\tau$ and $N_J$.

Suppose the conjugacy has been constructed through block $j-1$, where $j>J$.
To apply \eqref{av:increment} with $\Psi_0=\Psi_{j-1}$ and $\nu_0=\nu_{j-1}$, we first check transversality.
Averaging the conjugacy equation and using $\langle D\Psi_{j-1}\rangle=I$ yields
\[
 |\nu_{j-1}-\omega|
 =\left|\left\langle\left(\sum_{i=1}^{j-1}P_i\right)\circ\Psi_{j-1}\right\rangle\right|
 \leqslant\varepsilon .
\]
In particular, for $\varepsilon<d$ we have $\nu_{j-1}\in B_d(\omega)$.
The transversality bound on $B_{4d}(\omega)$ therefore holds throughout a fixed neighborhood of $\nu_{j-1}$.
Moreover, since $a_j\leqslant C\varepsilon$, we may require $Ca_j^2<d$ uniformly in $j$.
Thus the ball used in the fixed point argument of Section~\ref{av:step} lies in $B_{2d}(\omega)$.

It remains to control $D\Psi_{j-1}-I$ and the size of the two corrections at step $j$.
Fix $0<\eta<1/2$ below the smallness thresholds in Section~\ref{av:step}.
Since $\sum_{k=1}^\infty c_k=\varepsilon$ and $\sum_{k=1}^\infty c_k^2\leqslant\varepsilon^2$, we may choose $c_\omega$ so small that all the preceding smallness conditions hold and, for $\varepsilon\leqslant c_\omega$,
\[
 C_J\varepsilon+C\sum_{k=J+1}^\infty(a_k+b_{s,k}+b_{f,k})
 \leqslant C_J\varepsilon+C'\alpha^{-1}(\varepsilon+\varepsilon^2)<\eta ,
\]
where $C\geqslant1$ also dominates the constant in \eqref{av:increment}.
Since $\rho=c_*/N_{j-1}$, all the preceding strips contain $U_\rho$.
Hence the initial bound for $\Psi_J$ and the increments through step $j-1$ imply
\[
 |D\Psi_{j-1}-I|_{U_\rho}
 \leqslant C_J\varepsilon+C\sum_{k=J+1}^{j-1}(a_k+b_{s,k}+b_{f,k})<\eta .
\]
The same choice of $c_\omega$ ensures $a_j+b_{s,j}+b_{f,j}<\eta$.
Thus \eqref{av:increment} applies at step $j$, closing the induction.

By the same summability estimate, the periodic displacements $\Psi_j-\mathrm{id}$ form a Cauchy sequence in $C^1(\mathbb{T}^n)$.
Since $a_j^2+a_j(m\rho)^{-L}\leqslant 2a_j$, the parameter increments are also summable.
Consequently $(\Psi_j-\mathrm{id},\nu_j)$ converges in $C^1(\mathbb{T}^n)\times\mathbb{R}^n$ to a pair $(\Psi-\mathrm{id},\omega-Y)$.

The periodicity of $\Psi-\mathrm{id}$ and the bound $\|D\Psi-I\|_{C^0}<1$ ensure that $\Psi$ is a $C^1$ diffeomorphism homotopic to the identity.
To pass to the limit in the conjugacy equation, put $P^{(j)}=\sum_{i=1}^j P_i$ and observe that
\[
 \|P^{(j)}\circ\Psi_j-P\circ\Psi\|_{C^0}
 \leqslant \sum_{i=j+1}^\infty\|P_i\|_{C^0}
       +\|P\circ\Psi_j-P\circ\Psi\|_{C^0}\to0 .
\]
Indeed, the first term tends to zero by absolute convergence in $C^0$, and the second by uniform continuity of $P$ on $\mathbb{T}^n$.
We may therefore let $j\to+\infty$ in
\[
 D\Psi_j\,\omega=\nu_j+\left(\sum_{i=1}^{j}P_i\right)\circ\Psi_j .
\]
This proves \eqref{eq:conj}. Along any solution $x(t)$ of $\dot x=\omega+P(x)-Y$, we therefore have
\[
 \frac{d}{dt}\Psi^{-1}(x(t))=\omega,\quad
 x(t)=\Psi\big(\Psi^{-1}(x(0))+t\omega\big).
\]
Conversely, by \eqref{eq:conj} the displayed curve solves the equation for all $t\in\mathbb{R}$.
It is therefore the unique global solution through $x(0)$, and the conjugacy preserves time.
Averaging \eqref{eq:conj} yields $Y=\langle P\circ\Psi\rangle$, so $|Y|\leqslant\|P\|_{C^0}$.
The remaining estimate in \eqref{eq:bounds} follows from \eqref{av:increment} and the bound for $\Psi_J$.

For the conjugacy we used only the first inequality in \eqref{eq:gap}.
We now use the second one to prove \eqref{eq:rough}, taking just the centers of the same blocks.
Write $q_j=\mathbf e_{i(j)}$, fix real unit vectors $v_j$ and, for $\delta>0$, set
\[
 P(x)=\delta\sum_{j=1}^{\infty}\frac{2^{-j}}{w_j}\,v_j\cos(N_j x_{i(j)}).
\]
Then $\|P\|_{\mathcal X}=\delta$.
For $i(j)=i$, translation by $\pi\mathbf e_i/N_j$ multiplies the Fourier coefficient at $N_j\mathbf e_i$ by $-1$.
The corresponding coefficient of the difference therefore has norm $2|p_{N_j\mathbf e_i}|$, which is bounded by the $C^0$ norm of the difference.
By the second inequality in \eqref{eq:gap},
\[
 \frac{\omega_{P,i}(\pi/N_j)}{\mu(\pi/N_j)}
 \geqslant \frac{2|p_{N_j\mathbf e_i}|}{\mu(\pi/N_j)} =\frac{\delta 2^{-j}}{w_j\mu(\pi/N_j)}
 \geqslant \delta 2^j .
\]
Since each coordinate occurs infinitely often and $\delta>0$ is arbitrary, this proves \eqref{eq:rough} in every ball about zero.

We now complete the proof of Theorem~\ref{thm:one}.
\end{proof}

%\section*{Declaration of AI use}
%The authors provided the motivation for this work (in 2023) and developed the underlying mathematical ideas. In preparing the manuscript, they used ChatGPT (OpenAI, GPT-6) to assist with mathematical calculations and language polishing. The authors take full responsibility for the correctness of the mathematical arguments.

%\section*{Acknowledgements}
%Z. Tong was supported by the National Natural Science Foundation of China (Grant No. 12601347) and the China Postdoctoral Science Foundation (Grant No. 2025M783102). Y. Li was supported in part by the National Natural Science Foundation of China (Grant Nos. 12531009 and 12471183).


\begin{thebibliography}{BGGM98}
\setlength{\itemsep}{1.5pt plus .5pt minus .5pt}
\setlength{\parsep}{0pt}
\bibitem[ABT24]{ABT24}
C. Aistleitner, I. Berkes, R. Tichy,
Lacunary sequences in analysis, probability and number theory.
In: Diophantine Problems: Determinism, Randomness and Applications.
Panor. Synth\`eses 62, Soc. Math. France, Paris, 2024, pp.~1--60.
\url{https://arxiv.org/abs/2301.05561}

\bibitem[Alb05]{Alb05}
J. Albrecht,
Kleine Nenner bei $2\pi$-periodischen Vektorfeldern,
in \emph{Wer ist weise? der gute Lehr von jedem annimmt. Festschrift f\"ur Michael Albrecht zum 65. Geburtstag},
H. P. Delfosse and H. R. Yousefi (eds.), Traugott Bautz, Nordhausen, 2005, pp.~371--388.
\url{https://alm-paulusch.de/fest.pdf}

\bibitem[Alb07]{Alb07}
J. Albrecht,
On the existence of invariant tori in nearly-integrable Hamiltonian systems with finitely differentiable perturbations.
Regul. Chaotic Dyn. 12 (2007), no.~3, pp.~281--320.
\url{https://doi.org/10.1134/S1560354707030033}



\bibitem[Arn63]{Arn63}
V. Arnol'd,
Proof of a theorem of A. N. Kolmogorov on the invariance of quasi-periodic motions under small perturbations of the Hamiltonian.
Russian Math. Surveys 18 (1963), no.~5, pp.~9--36.
\url{https://doi.org/10.1070/RM1963v018n05ABEH004130}


\bibitem[AS26]{AS26}
T. Alazard, C. Shao,
KAM via standard fixed point theorems.
Forum Math. Sigma 14 (2026), Paper No.~e72.
\url{https://doi.org/10.1017/fms.2026.10207}

\bibitem[Bou20]{Bou20}
A. Bounemoura,
Positive measure of KAM tori for finitely differentiable Hamiltonians.
J. \'Ec. polytech. Math. 7 (2020), pp.~1113--1132.
\url{https://doi.org/10.5802/jep.137}

\bibitem[CP18]{CP18}
L. Chierchia, M. Procesi,
Kolmogorov-Arnold-Moser (KAM) Theory for Finite and Infinite Dimensional Systems.
In: Encyclopedia of Complexity and Systems Science, R. Meyers (ed.).
Springer, New York, 2018, pp.~1--45.
\url{https://doi.org/10.1007/978-3-642-27737-5_302-3}

\bibitem[CW13]{CW13}
C. Cheng, L. Wang,
Destruction of Lagrangian torus for positive definite Hamiltonian systems.
Geom. Funct. Anal. 23 (2013), pp.~848--866.
\url{https://doi.org/10.1007/s00039-013-0213-z}

\bibitem[CF17]{CF17}
C. Cuny, A. Fan,
Study of almost everywhere convergence of series by mean of martingale methods.
Stochastic Process. Appl. 127 (2017), no.~8, pp.~2725--2750.
\url{https://doi.org/10.1016/j.spa.2016.12.006}

\bibitem[dM80]{dM80}
B. de Mathan,
Numbers contravening a condition in density modulo 1.
Acta Math. Acad. Sci. Hungar. 36 (1980), pp.~237--241.
\url{https://doi.org/10.1007/BF01898138}

\bibitem[Erd75]{Erd75}
P. Erd\H{o}s,
Problems and results on Diophantine approximations (II).
In: R\'epartition modulo 1, G. Rauzy (ed.).
Lecture Notes in Math. 475, Springer, Berlin, 1975, pp.~89--99.
\url{https://doi.org/10.1007/BFb0074258}

\bibitem[ET57]{ET57}
P. Erd\H{o}s, S. Taylor,
On the set of points of convergence of a lacunary trigonometric series and the equidistribution properties of related sequences.
Proc. London Math. Soc. (3) 7 (1957), pp.~598--615.
\url{https://doi.org/10.1112/plms/s3-7.1.598}

\bibitem[FW07]{FW07}
B. Fayad, A. Windsor,
A dichotomy between discrete and continuous spectrum for a class of special flows over rotations.
J. Mod. Dyn. 1 (2007), pp.~107--122.
\url{https://doi.org/10.3934/jmd.2007.1.107}

\bibitem[Fur61]{Fur61}
H. Furstenberg,
Strict ergodicity and transformation of the torus.
Amer. J. Math. 83 (1961), pp.~573--601.
\url{https://doi.org/10.2307/2372899}

\bibitem[Her83]{Her83}
M. Herman,
Sur les courbes invariantes par les diff\'eomorphismes de l'anneau. Vol. I.
Ast\'erisque 103--104 (1983), pp.~1--221.
\url{https://www.numdam.org/item/AST_1983__103-104__1_0/}

\bibitem[Her98]{Her98}
M. Herman,
Some open problems in dynamical systems.
Doc. Math., Extra Vol. ICM 1998, II (1998), pp.~797--808.
\url{https://doi.org/10.4171/DMS/1-2/76}

\bibitem[Her04]{Her04}
M. Herman,
$L^2$ regularity of measurable solutions of a finite-difference equation of the circle.
Ergodic Theory Dynam. Systems 24 (2004), pp.~1277--1281.
\url{https://doi.org/10.1017/S0143385704000409}

\bibitem[Kah64]{Kah64}
J. Kahane,
Lacunary Taylor and Fourier series.
Bull. Amer. Math. Soc. 70 (1964), pp.~199--213.
\url{https://doi.org/10.1090/S0002-9904-1964-11080-6}

\bibitem[Kat01]{Kat01}
A. Katok, in collaboration with E. Robinson, Jr.,
Cocycles, cohomology and combinatorial constructions in ergodic theory.
In: Smooth Ergodic Theory and Its Applications.
Proc. Sympos. Pure Math. 69 (2001), pp.~107--173.
\url{https://doi.org/10.1090/pspum/069/1858535}

\bibitem[Kol54]{Kol54}
A. Kolmogorov,
On the conservation of conditionally periodic motions under small perturbation of the Hamiltonian.
Dokl. Akad. Nauk SSSR 98 (1954), pp.~527--530 (in Russian).

\bibitem[Kou20]{Kou20}
C. Koudjinan,
A KAM theorem for finitely differentiable Hamiltonian systems.
J. Differential Equations 269 (2020), no.~6, pp.~4720--4750.
\url{https://doi.org/10.1016/j.jde.2020.03.044}

\bibitem[Kuk04]{Kuk04}
S. Kuksin,
Fifteen years of KAM for PDE.
In: Geometry, Topology, and Mathematical Physics.
Amer. Math. Soc. Transl. Ser. 2, 212 (2004), pp.~237--258.
\url{https://doi.org/10.1090/trans2/212/12}

\bibitem[Mat84]{Mat84}
J. Mather,
Non-existence of invariant circles.
Ergodic Theory Dynam. Systems 4 (1984), pp.~301--309.
\url{https://doi.org/10.1017/S0143385700002455}

\bibitem[Mos62]{Mos62}
J. Moser,
On invariant curves of area-preserving mappings of an annulus.
Nachr. Akad. Wiss. G\"ottingen Math.-Phys. Kl. II (1962), pp.~1--20.
\url{https://katalog.bibliothek.kit.edu/bib/509387}

\bibitem[Mos66]{Mos66}
J. Moser,
A rapidly convergent iteration method and non-linear differential equations. II.
Ann. Scuola Norm. Sup. Pisa Cl. Sci. (3) 20 (1966), pp.~499--535.
\url{https://www.numdam.org/item/ASNSP_1966_3_20_3_499_0/}

\bibitem[Mos67]{Mos67}
J. Moser,
Convergent series expansions for quasi-periodic motions.
Math. Ann. 169 (1967), pp.~136--176.
\url{https://doi.org/10.1007/BF01399536}

\bibitem[Nei84]{Nei84}
A. Neishtadt,
The separation of motions in systems with rapidly rotating phase.
J. Appl. Math. Mech. 48 (1984), pp.~133--139.
\url{https://doi.org/10.1016/0021-8928(84)90078-9}

\bibitem[Pau26a]{Pau26a}
J. Paulusch,
Linearization of vector fields on the $n$-torus of class $C^n$ with Dini continuous highest derivatives.
Preprint, 2026.
\url{https://doi.org/10.48550/arXiv.2611.36224}

\bibitem[Pau26b]{Pau26b}
J. Paulusch,
Differentiable invariant tori in nearly integrable Hamiltonian systems with $C^{2n}$ perturbations satisfying a Dini condition.
Preprint, 2026.
\url{https://doi.org/10.48550/arXiv.2611.37156}

\bibitem[Pau26c]{Pau26c}
J. Paulusch,
Invariant Lagrangian tori of class $C^n$ in nearly integrable Hamiltonian systems with $C^{2n}$ perturbations satisfying a Dini condition.
Preprint, 2026.
\url{https://doi.org/10.48550/arXiv.2612.03314}

\bibitem[PS10]{PS10}
Y. Peres, W. Schlag,
Two Erd\H{o}s problems on lacunary sequences: Chromatic number and Diophantine approximation.
Bull. Lond. Math. Soc. 42 (2010), pp.~295--300.
\url{https://doi.org/10.1112/blms/bdp126}

\bibitem[Pol79]{Pol79}
A. Pollington,
On the density of sequence $\{n_k\xi\}$.
Illinois J. Math. 23 (1979), pp.~511--515.
\url{https://doi.org/10.1215/ijm/1256047933}

\bibitem[Pos01]{Pos01}
J. P\"oschel,
A lecture on the classical KAM theorem.
In: Smooth Ergodic Theory and Its Applications.
Proc. Sympos. Pure Math. 69 (2001), pp.~707--732.
\url{https://doi.org/10.1090/pspum/069/1858551}

\bibitem[Pos21]{Pos21}
J. P\"oschel,
KAM below $C^n$.
Preprint, 2021.
\url{https://doi.org/10.48550/arXiv.2104.01866}

\bibitem[Rud60]{Rud60}
W. Rudin,
Trigonometric series with gaps.
J. Math. Mech. 9 (1960), pp.~203--227.
\url{https://doi.org/10.1512/iumj.1960.9.59013}

\bibitem[Rus75]{Rus75}
H. R\"ussmann,
On optimal estimates for the solutions of linear partial differential equations of first order with constant coefficients on the torus.
In: Dynamical Systems, Theory and Applications, J. Moser (ed.).
Lecture Notes in Phys. 38, Springer, Berlin, 1975, pp.~598--624.
\url{https://doi.org/10.1007/3-540-07171-7_19}

\bibitem[Sal04]{Sal04}
D. Salamon,
The Kolmogorov--Arnold--Moser theorem.
Math. Phys. Electron. J. 10 (2004), Paper 3, 37 pp.
\url{https://web.ma.utexas.edu/mpej/Vol/10/3.pdf}

\bibitem[Sev03]{Sev03}
M. Sevryuk,
The classical KAM theory at the dawn of the twenty-first century.
Mosc. Math. J. 3 (2003), no.~3, pp.~1113--1144.
\url{https://doi.org/10.17323/1609-4514-2003-3-3-1113-1144}

\bibitem[Sid30]{Sid30}
S. Sidon,
Ein Satz \"uber trigonometrische Polynome mit L\"ucken und seine Anwendung in der Theorie der Fourier-Reihen.
J. Reine Angew. Math. 163 (1930), pp.~251--252.
\url{https://doi.org/10.1515/crll.1930.163.251}

\bibitem[Tak71]{Tak71}
F. Takens,
A $C^1$ counterexample to Moser's twist theorem.
Indag. Math. (Proc.) 74 (1971), pp.~379--386.
\url{https://doi.org/10.1016/S1385-7258(71)80045-8}

\bibitem[TL23]{TL23}
Z. Tong, Y. Li,
Towards sharp regularity: Full-dimensional tori in $C^\infty$ vector fields over $\mathbb{T}^\infty$.
Preprint, 2023.
\url{https://doi.org/10.48550/arXiv.2306.08211}


\bibitem[TL25]{TL25}
Z. Tong, Y. Li,
Towards continuity: universal frequency-preserving KAM persistence and remaining regularity in nearly non-integrable Hamiltonian systems.
Commun. Contemp. Math. 27 (2025), no.~6, Paper No.~2450038, 42~pp.
\url{https://doi.org/10.1142/S021919972450038X}

\bibitem[TL26]{TL26}
Z. Tong, Y. Li,
Sharp regularity of a weighted Sobolev space over $\mathbb{T}^n$ and its relation to finitely differentiable KAM theory.
Preprint, 2026.
\url{https://doi.org/10.48550/arXiv.2604.04665}

\bibitem[Ton26]{Ton26}
Z. Tong,
Exponential convergence can happen in weighted Birkhoff averages via quasi-periodicity with arbitrary nonresonance and low regularity.
Bull. Lond. Math. Soc. 58 (2026), Paper No.~e70474, 14~pp.
\url{https://doi.org/10.1112/blms.70474}

\bibitem[Wan14]{Wan14}
L. Wang,
Total destruction of Lagrangian tori.
J. Math. Anal. Appl. 410 (2014), pp.~827--836.
\url{https://doi.org/10.1016/j.jmaa.2013.09.018}

\bibitem[Wan22]{Wan22}
L. Wang,
Quantitative destruction of invariant circles.
Discrete Contin. Dyn. Syst. 42 (2022), pp.~1569--1583.
\url{https://doi.org/10.3934/dcds.2021164}

\bibitem[Wan27]{Wan27}
L. Wang,
Quantitative destruction and persistence of Lagrangian torus in Hamiltonian systems.
Discrete Contin. Dyn. Syst. 59 (2027), pp.~203--225.
\url{https://doi.org/10.3934/dcds.2026164}

\bibitem[Zeh75]{Zeh75}
E. Zehnder,
Generalized implicit function theorems with applications to some small divisor problems. I.
Comm. Pure Appl. Math. 28 (1975), pp.~91--140.
\url{https://doi.org/10.1002/cpa.3160280104}

\bibitem[Zyg32]{Zyg32}
A. Zygmund,
On lacunary trigonometric series.
Trans. Amer. Math. Soc. 34 (1932), pp.~435--446.
\url{https://doi.org/10.1090/S0002-9947-1932-1501647-3}
\end{thebibliography}
\end{document}